\documentclass[11pt, reqno]{amsart}
\usepackage[a4paper, margin=30mm]{geometry}
\usepackage{amsmath}
\usepackage{amssymb}
\usepackage{amsthm}
\usepackage{mathrsfs}
\usepackage{url}
\newtheorem{dfn}{Definition}[section]
\newtheorem{thm}[dfn]{Theorem}
\newtheorem{prop}[dfn]{Proposition}

\newtheorem{rem}[dfn]{Remark}

\newtheorem{exm}[dfn]{Example}
\usepackage{color}
\usepackage[bookmarks=false,draft=false,breaklinks,colorlinks]{hyperref}

\begin{document}

\title{Some Remarks on Riemannian Metrics on Positive Definite Matrices Related to Means}
\author{Yutaro Nakagawa}
\address{
Graduate School of Mathematics, Nagoya University, 
Furocho, Chikusaku, Nagoya, 464-8602, Japan
}
\email{yutaro-nakagawa@ymail.ne.jp}

\maketitle


\begin{abstract}
It is known that a Riemannian metric $K^{\phi}$ associated with a positive kernel function given by $\phi(x, y)=M(x, y)^{\theta}$ 
is defined on the manifold of positive definite matrices, where $\theta$ is a real number and $M$ is a smooth symmetric homogeneous mean.  
The first purpose of these notes is to give a counterexample to the distance formula in \cite[Theorem 1.1]{Hia12}.  
Moreover, with an idea to establish the counterexample, it is shown that a geodesic shortest curve does not exist in general if $\theta>3$. 
\end{abstract}


\section{Introduction}

Let $\mathbb{P}_{n}$ denote the set of all $n \times n$ positive-definite matrices. 
For the trace metric on $\mathbb{P}_{n}$, the geometric mean $A \# B$ is the midpoint of the unique geodesic shortest curve joining $A, B \in \mathbb{P}_{n}$. 
(See e.g., \cite{Bha06, Bha07, Moa05}). 
This point of view naturally leads to the following question:  
Which other metrics admit a unique geodesic shortest curve between any $A, B \in \mathbb{P}_{n}$? 
It is fundamental to address this question in matrix analysis since a geodesic midpoint of such a unique geodesic shortest curve gives a natural candidate for a matrix mean.  
In fact, Hiai and Petz \cite{Hia12} observed this connection and studied a family of Riemannian metrics associated with a positive kernel function $\phi(x, y)=M(x, y)^{\theta}$, 
where $M$ is a smooth symmetric homogeneous mean of two positive numbers (see \cite[Definition 3.1]{Hia03}) and $\theta \in \mathbb{R}$. 
Note that the trace metric corresponds to $M(x, y)=\sqrt{xy}$ and $\theta=2$. 
It is also fundamental to calculate the length of a geodesic shortest curve in the study of Riemannian geometry. 
For Riemannian metrics induced by positive kernel functions, 
Hiai and Petz \cite[Theorem 1.1]{Hia12} gave an explicit parametrization of a geodesic shortest curve joining commuting $A, B \in \mathbb{P}_{n}$, 
together with a formula for its length. 
Moreover, they conjectured that a geodesic shortest curve joining any two positive-definite matrices exists and is unique for every Riemannian metric induced by a positive kernel function. 

The first purpose of these notes is to give a counterexample to the distance formula in \cite[Theorem 1.1]{Hia12}. 
Moreover, by using an idea to establish the counterexample, 
it is shown that a geodesic shortest curve does not exist for a Riemannian metric associated with a positive kernel function $\phi(x, y)=M(x, y)^{\theta}$ with $\theta>3$. 

These notes are organized as follows: 
Section 2 is preliminaries. 
Section 3 establishes a counterexample to \cite[Theorem 1.1]{Hia12}. 
Section 4 is devoted to show that a geodesic shortest curve does not always exist for a Riemannian metric associated with a positive kernel function $\phi(x, y)=M(x, y)^{\theta}$ with $\theta>3$. 


\section{Preliminaries}

Let $\mathbb{M}_{n}$, $\mathbb{H}_{n}$ and $\mathbb{P}_{n}$ denote 
the set of all $n \times n$ complex matrices, 
the set of all $n \times n$ Hermitian matrices and 
the set of all $n \times n$ positive-definite matrices, respectively. 
Let $\mathbb{D}_{n}^{++}$ denote the set of all $n \times n$ diagonal positive-definite matrices. 
The Hilbert-Schmidt inner product $\langle \cdot, \cdot \rangle_{\mathrm{HS}}$ on $\mathbb{M}_{n}$ is defined by 
$\langle X, Y \rangle_{\mathrm{HS}}=\mathrm{Tr}(X^{\ast}Y)$
and it induces the Hilbert-Schmidt norm $\| \cdot \|_{\mathrm{HS}}$ defined by $\|X\|_{\mathrm{HS}}:=\sqrt{\mathrm{Tr}(X^{\ast}X)}$. 

It is well known that $\mathbb{H}_{n}$ with the Hilbert-Schmidt inner product is identified with $\mathbb{R}^{n^{2}}$, 
$\mathbb{P}_{n}$ is an open subset of $\mathbb{H}_{n}$, 
and hence, $\mathbb{P}_{n}$ admits the smooth manifold structure and the tangent space at each point is $\mathbb{H}_{n}$. 
See for instance \cite[Chapter 6]{Bha07} for more details on the geometry of $\mathbb{P}_{n}$. 

We give a brief exposition of Riemannian metrics on $\mathbb{P}_{n}$ induced by positive kernel functions.  
See \cite{Hia09} and \cite{Hia12} for more details. 

\begin{dfn}[{\cite[Definition 3.1]{Hia03}}]\label{symhomo}
A function $M : (0, \infty) \times (0, \infty) \to (0, \infty)$ is called a symmetric homogeneous mean if 
  \begin{itemize}
    \item $M(x, y)=M(y, x)$ for all $x ,y \in (0, \infty)$, 
    \item $M(\alpha x, \alpha y)=\alpha M(x, y)$ for all $x ,y, \alpha \in (0, \infty)$, 
    \item $M(x, y)$ is non-decreasing in $x$ and $y$, 
    \item $\min\{x, y\} \leq M(x, y) \leq \max\{x, y\}$. 
  \end{itemize}
Let $\mathfrak{M}_{0}$ denote the set of all symmetric homogeneous means that are smooth, i.e., $M(1, x)$ is smooth. 
\end{dfn}

Let $D \in \mathbb{P}_{n}$. 
The {\it{left multiplication operator}} $\mathbf{L}_{D}$ and the {\it{right multiplication operator}} $\mathbf{R}_{D}$ 
on the Hilbert space $(\mathbb{M}_{n}, \langle \cdot, \cdot \rangle_{\mathrm{HS}})$ 
are defined by $\mathbf{L}_{D}X=DX$ and $\mathbf{R}_{D}X=XD$, respectively, for any $X \in \mathbb{M}_{n}$. 
For a symmetric and smooth function $\phi : (0, \infty) \times (0, \infty) \to (0, \infty)$ 
and $D \in \mathbb{P}_{n}$ with the spectral decomposition $D=\sum_{i=1}^{k} \lambda_{i}P_{i}$, 
a positive operator $\phi(\mathbf{L}_{D}, \mathbf{R}_{D})$ on $(\mathbb{M}_{n}, \langle \cdot, \cdot \rangle_{\mathrm{HS}})$ is defined by 
\[
\phi(\mathbf{L}_{D}, \mathbf{R}_{D})X:=\sum_{i, j=1}^{k} \phi(\lambda_{i}, \lambda_{j})P_{i}XP_{j}
\]
for all $X \in \mathbb{M}_{n}$. 
Moreover, we can define a Riemannian metric $K^{\phi}$ on $\mathbb{P}_{n}$ by 
\[
K_{D}^{\phi}(H, K):=\sum_{i, j=1}^{k}\phi(\lambda_{i}, \lambda_{j})^{-1}\mathrm{Tr}(P_{i}HP_{j}K), \ D \in \mathbb{P}_{n}, \ H, K \in T_{D}\mathbb{P}_{n}=\mathbb{H}_{n}, 
\]
where $D$ has the spectral decomposition $\sum_{i=1}^{k} \lambda_{i}P_{i}$. 
In particular, if $D$ is a diagonal matrix $\mathrm{diag}(\lambda_{1}, \cdots, \lambda_{n})$, 
$K_{D}^{\phi}(H, H)=\sum_{i, j=1}^{n}\phi(\lambda_{i}, \lambda_{j})^{-1}|h_{ij}|^{2}$ for each $H=\{h_{ij}\}_{1 \leq i, j \leq n}$. 
It is easy to see that $K_{UDU^{\ast}}^{\phi}(UHU^{\ast}, UKU^{\ast})=K_{D}^{\phi}(H, K)$ for all unitary matrices $U \in \mathbb{M}_{n}$. 
We will repeatedly use these two facts throughout these notes to simplify computation of metrics. 

Fix a symmetric and smooth function $\phi : (0, \infty) \times (0, \infty) \to (0, \infty)$ and the induced Riemannian metric $K^{\phi}$ on $\mathbb{P}_{n}$. 
Let $\gamma : [0, 1] \to \mathbb{P}_{n}$ be a $C^{1}$-curve. 
The {\it length} $L_{\phi}(\gamma)$ of $\gamma$ with respect to $K^{\phi}$ is defined by 
\[
L_{\phi}(\gamma):=\int_{0}^{1} \sqrt{K_{\gamma(t)}^{\phi}(\gamma^{\prime}(t), \gamma^{\prime}(t))}\,dt. 
\]
The {\it geodesic distance} $\delta_{\phi}(A, B)$ between $A \in \mathbb{P}_{n}$ and $B \in \mathbb{P}_{n}$ with respect to $K^{\phi}$ is defined by 
\[
\delta_{\phi}(A, B):=\inf\{L_{\phi}(\gamma) : \gamma \ \text{is a} \ C^{1} \text{-curve from} \ A \ \text{to} \ B \}. 
\]
A $C^{1}$-curve $\gamma : [0, 1] \to \mathbb{P}_{n}$ with $\gamma(0)=A$ and $\gamma(1)=B$ is called the {\it geodesic shortest curve} joining $A$ and $B$ 
with respect to $K^{\phi}$ if $L_{\phi}(\gamma)=\delta_{\phi}(A, B)$. 

The main object in these notes is a metric $K^{\phi}$ induced by a function $\phi(x, y):=M(x, y)^{\theta}$, 
where $M \in \mathfrak{M}_{0}$ and $\theta \in \mathbb{R}$. 


\section{On \cite[Theorem 1.1]{Hia12}}

We first recall \cite[Theorem 1.1]{Hia12}. 

\begin{thm}[{\cite[Theorem 1.1]{Hia12}}]\label{HiaiPetz} 
Let $\phi(x, y):=M(x, y)^{\theta}$ with $M \in \mathfrak{M}_{0}$ and $\theta \in \mathbb{R}$. 
If $A, B \in \mathbb{P}_{n}$ are commuting, then 
\[
\delta_{\phi}(A, B)=
\begin{cases}
\frac{1}{\left|1-{\theta}/{2}\right|}\|A^{1-\theta/2}-B^{1-\theta/2}\|_{\mathrm{HS}} \ &\text{if} \ \theta \neq 2, \\
\|\log{A}-\log{B}\|_{\mathrm{HS}} \ &\text{if} \ \theta=2, 
\end{cases}
\]
and a geodesic shortest curve from $A$ to $B$ is given by 
\[
\gamma_{A, B}(t):=
\begin{cases}
((1-t)A^{1-\theta/2}+tB^{1-\theta/2})^\frac{1}{1-\theta/2}, \ &0 \leq t \leq 1 \ \text{if} \ \theta \neq 2, \\
\exp((1-t)\log{A}+t\log{B}), \ &0 \leq t \leq 1 \ \text{if} \ \theta=2, 
\end{cases}
\]
independently of the choice of $M \in \mathfrak{M}_{0}$. 
\end{thm}

Here is a counterexample to Theorem $\ref{HiaiPetz}$. 

\begin{exm}\label{counterexm}
Let $M$ be the arithmetic mean, i.e., $M(x, y):=(x+y)/2$ for $x, y \in (0, \infty)$, 
\[
A=\begin{bmatrix} e^{2} & 0 \\ 0 & e^{-2} \end{bmatrix}, \quad B=\begin{bmatrix} e^{-2} & 0 \\ 0 & e^{2} \end{bmatrix}
\]
and 
\[
U(t)=\begin{bmatrix} \cos((\pi t)/2) & -\sin((\pi t)/2) \\ \sin((\pi t)/2) & \cos((\pi t)/2) \end{bmatrix}
\]
for $t \in [0, 1]$. 
Clearly, $A$ and $B$ commute.  

Let $\phi(x ,y)=M(x, y)^{2}$ and $\gamma(t)=U(t)AU(t)^{\ast}$. 
Then, $\gamma$ is a smooth curve in $\mathbb{P}_{2}$ with $\gamma(0)=A$ and $\gamma(1)=B$. 
Since 
\[
\gamma^{\prime}(t)=
\frac{(e^{2}-e^{-2})\pi}{2}\begin{bmatrix} -\sin(\pi t) & \cos(\pi t) \\ \cos(\pi t) & \sin(\pi t) \end{bmatrix}
\]
and 
\[
U(t)^{\ast}\gamma^{\prime}(t)U(t)=
\frac{(e^{2}-e^{-2})\pi}{2}\begin{bmatrix} 0 & 1 \\ 1 & 0 \end{bmatrix}, 
\]
it follows that 
\begin{align*}
K_{\gamma(t)}^{\phi}(\gamma^{\prime}(t), \gamma^{\prime}(t))
&=K_{U(t)^{\ast}\gamma(t)U(t)}^{\phi}(U(t)^{\ast}\gamma^{\prime}(t)U(t), U(t)^{\ast}\gamma^{\prime}(t)U(t)) \\
&=K_{A}^{\phi}(U(t)^{\ast}\gamma^{\prime}(t)U(t), U(t)^{\ast}\gamma^{\prime}(t)U(t)) \\
&=2\pi^{2}\tanh^{2}{2}
\end{align*}
for every $t \in [0, 1]$. 
Then, by definition, 
\[
L_{\phi}(\gamma)=\int_{0}^{1}\sqrt{K_{\gamma(t)}^{\phi}(\gamma^{\prime}(t), \gamma^{\prime}(t))}\,dt=\sqrt{2}\pi\tanh{2}.
\]
On the other hand, $\|\log{A}-\log{B}\|_{\mathrm{HS}}=4\sqrt{2}$. 
Note that $\pi\tanh{2}=\pi(e^{2}-e^{-2})/(e^{2}+e^{-2})<\pi<4$. 
This yields 
\[
\delta_{\phi}(A, B) \leq L_{\phi}(\gamma)=\sqrt{2}\pi\tanh{2}<4\sqrt{2}=\|\log{A}-\log{B}\|_{\mathrm{HS}}. 
\]
\end{exm}

We need the following notion to add an appropriate assumption to Theorem $\ref{HiaiPetz}$. 

\begin{dfn}[{\cite[Definition 2]{Can18}}]\label{spcomono}
A pair of $n \times n$ real symmetric matrices $A$ and $B$ is said to be {\it spectrally comonotone} 
if there exists an $n \times n$ orthogonal matrix $U$ such that 
$U^{T}AU$ and $U^{T}BU$ are both diagonal matrices with the diagonal entries sorted in non-increasing (equivalently, non-decreasing) order. 
\end{dfn}

Spectral comonotonicity is defined for real symmetric matrices in \cite{Can18}. 
However, it can be naturally defined for Hermitian matrices in exactly the same manner 
and we say that, in these notes, a pair of $n \times n$ Hermitian matrices $A$ and $B$ is said to be spectrally comonotone 
if there exists an $n \times n$ unitary matrix $U$ such that 
$U^{\ast}AU$ and $U^{\ast}BU$ are both diagonal matrices with the diagonal entries sorted in non-increasing (equivalently, non-decreasing) order. 

The formulae in Theorem $\ref{HiaiPetz}$ (\cite[Theorem 1.1]{Hia12}) hold if the spectral comonotonicity is assumed. 

\begin{prop}\label{revisedthm}
Let $\phi(x, y):=M(x, y)^{\theta}$ with $M \in \mathfrak{M}_{0}$ and $\theta \in \mathbb{R}$. 
If $A, B \in \mathbb{P}_{n}$ are spectrally comonotone, then 
\[
\delta_{\phi}(A, B)=
\begin{cases}
\frac{1}{\left|1-{\theta}/{2}\right|}\|A^{1-\theta/2}-B^{1-\theta/2}\|_{\mathrm{HS}} \ &\text{if} \ \theta \neq 2, \\
\|\log{A}-\log{B}\|_{\mathrm{HS}} \ &\text{if} \ \theta=2, 
\end{cases}
\]
and a geodesic shortest curve from $A$ to $B$ is given by 
\[
\gamma_{A, B}(t):=
\begin{cases}
((1-t)A^{1-\theta/2}+tB^{1-\theta/2})^\frac{1}{1-\theta/2}, \ &0 \leq t \leq 1 \ \text{if} \ \theta \neq 2, \\
\exp((1-t)\log{A}+t\log{B}), \ &0 \leq t \leq 1 \ \text{if} \ \theta=2, 
\end{cases}
\]
independently of the choice of $M \in \mathfrak{M}_{0}$. 
\end{prop}

Note that $A, B \in \mathbb{P}_{n}$ are spectrally comonotone 
if and only if 
there exists an $n \times n$ unitary matrix $U$ such that 
$U^{\ast}AU$ and $U^{\ast}BU$ are both diagonal matrices with the diagonal entries sorted in non-\underline{decreasing} order. 

In the proof given in \cite{Hia12}, 
the authors assume that $A$ and $B$ are diagonal matrices, 
choose an arbitrary $C^{1}$-curve from $A$ to $B$ and 
choose a diagonalization 
\[
\gamma(t)=U(t){\mathrm{diag}}(\lambda_{1}(t), \cdots, \lambda_{n}(t))U(t)^{\ast}
\]
in such a way that 
$\lambda_{1}(t) \leq \cdots \leq \lambda_{n}(t)$, 
where $U(t)$ is unitary for each $t$.  
They then defined a curve 
\[
\xi(t):={\mathrm{diag}}\left(\frac{1}{\alpha}\lambda_{1}(t)^{\alpha}, \cdots, \frac{1}{\alpha}\lambda_{n}(t)^{\alpha}\right), \quad 0 \leq t \leq 1, 
\]
where $\alpha:=1-\theta/2$ and $\theta \neq 2$. 
They state that $\xi$ is a curve from $\alpha^{-1}A^{\alpha}$ to $\alpha^{-1}B^{\alpha}$. 
However, this is not true. 
This can be seen as follows: 
Let 
\[
C=\begin{bmatrix} 1 & 0 \\ 0 & 2 \end{bmatrix}, \quad D=\begin{bmatrix} 2 & 0 \\ 0 & 1 \end{bmatrix}, \quad 
U(t)=\begin{bmatrix} \cos((\pi t)/2) & -\sin((\pi t)/2) \\ \sin((\pi t)/2) & \cos((\pi t)/2) \end{bmatrix}
\]
and $\gamma(t)=U(t)CU(t)^{\ast}$ for all $t \in [0, 1]$. 
Clearly, $\gamma$ is a smooth curve, $\gamma(t) \in \mathbb{P}_{2}$ for every $t \in [0, 1]$, $\gamma(0)=C$ and $\gamma(1)=D$. 
Moreover, $\lambda_{1}(t)=1$ and $\lambda_{2}(t)=2$ for any $t \in [0, 1]$. 
Then, 
\[
\xi(t)=\frac{1}{\alpha}\begin{bmatrix} 1 & 0 \\ 0 & 2^{\alpha} \end{bmatrix}. 
\]
However, we have $\xi(1) \neq \alpha^{-1}D^{\alpha}$. 

Therefore, assuming spectral comonotonicity, we see that the formulae in Theorem $\ref{HiaiPetz}$ hold.  
Since the proof of Theorem $\ref{revisedthm}$ is the same as the original except for this point, we omit it. 

\begin{rem}
In the present context, it seems natural to expect a simple criterion for spectral comonotonicity. 
In fact, it is essentially given in the proof of Proposition 6 in \cite{Can18}. 
However, it is not explicitly stated, and hence, we give it in this remark. 

Let $A, B \in \mathbb{P}_{n}$. 
In \cite{Can18}, it is shown that $A$ and $B$ are spectrally comonotone if and only if 
\[
\sup_{U \in \mathbb{U}_{n}} \mathrm{Tr}(U^{\ast}AUB)=\mathrm{Tr}(AB), 
\]
where $\mathbb{U}_{n}$ is the set of all $n \times n$ unitary matrices. 
In \cite{Mir59}, a variational expression 
\[
\sup_{U \in \mathbb{U}_{n}} \mathrm{Tr}(U^{\ast}AUB)=\sum_{i=1}^{n} \lambda_{i}^{\downarrow}(A)\lambda_{i}^{\downarrow}(B)
\]
is given, where $\lambda_{1}^{\downarrow}(A), \cdots, \lambda_{n}^{\downarrow}(A)$ denote the eigenvalues of $A$, 
rearranged in non-increasing order and counted with multiplicity. 
Therefore, it follows that $A$ and $B$ are spectrally comonotone if and only if 
\[
\mathrm{Tr}(AB)=\sum_{i=1}^{n} \lambda_{i}^{\downarrow}(A)\lambda_{i}^{\downarrow}(B)
\]
holds. 
Moreover, we have $\min_{U \in \mathbb{U}_{n}}\|A-UBU^{\ast}\|_{\rm HS} \leq \|A-B\|_{\rm HS}$ and equality holds 
if and only if $A$ and $B$ are spectrally comonotone. 
\end{rem}


\section{On the Existence of Geodesic Shortest Curves}

In \cite{Hia12}, Hiai and Petz conjectured that a geodesic shortest curve joining $A, B \in \mathbb{P}_{n}$ exists 
and is even unique (up to parametrization) for every Riemannian metric $K^{\phi}$ and for every $A, B \in \mathbb{P}_{n}$, 
where $\phi(x, y)=M(x, y)^{\theta}$ and $M \in \mathfrak{M}_{0}$. 
The following proposition gives a partial negative answer to their conjecture. 

\begin{thm}\label{conj}
Let $M \in \mathfrak{M}_{0}$ be the arithmetic mean, $\theta>3$ and set $\phi(x, y)=M(x, y)^{\theta}$.  
There exist $A, B \in \mathbb{P}_{2}$ with no geodesic shortest curves joining $A$ and $B$. 
\end{thm}

\begin{proof}
Fix $\theta>3$ and we define a function $f_{\theta} : [0, 1) \to \mathbb{R}$ by 
\[
f_{\theta}(s)=\frac{2^{\theta}(1-s)^{2}}{(1+s)^{\theta}}\left(\frac{\theta}{2}-1\right)^{2}.
\]
Let $s_{0}=(\theta-3)/(\theta-1) \in (0, 1)$. 
Then we have
\[
f_{\theta}(s_{0})=\left(1+\frac{1}{\theta-2}\right)^{\theta-2}>2
\]
by Bernoulli's inequality. 
Since $f_{\theta}$ with a fixed $\theta>3$ is monotonically decreasing, 
$2<f_{\theta}(s_{0}) \leq f_{\theta}(s)$ holds for all $s \in [0, s_{0}]$. 
Put $M_{\theta}:=(5^{2/(\theta-2)})/s_{0}$ and choose $a, b>0$ so that $a/b>M_{\theta}$. 
Let 
\[
A=\begin{bmatrix} a & 0 \\ 0 & b \end{bmatrix} 
\quad \text{and} \quad 
B=\begin{bmatrix} b & 0 \\ 0 & a \end{bmatrix}. 
\] 

We will show 
\[
\delta_{\phi}(A, B) \leq \frac{2a^{1-\theta/2}}{\theta/2-1}. 
\]
Let $R>a$, $h(s):=3s^{2}-2s^{3}$ and 
\[
U(s)=\begin{bmatrix} \cos((\pi s)/2) & -\sin((\pi s)/2) \\ \sin((\pi s)/2) & \cos((\pi s)/2) \end{bmatrix}. 
\]
With these $R$, $h(s)$ and $U(s)$, we define a $C^{1}$-curve $\gamma_{R} : [0, 1] \to \mathbb{P}_{2}$ by 
\[
\gamma_{R}(s)=
\begin{cases}
\gamma_{R, 1}(s)=\begin{bmatrix} a+(R-a)h(3s) & 0 \\ 0 & b \end{bmatrix}, \quad &\displaystyle{0 \leq s \leq \frac{1}{3}}, \\
\gamma_{R, 2}(s)=U(h(3s-1))\begin{bmatrix} R & 0 \\ 0 & b \end{bmatrix}U(h(3s-1))^{\ast}, \quad &\displaystyle{\frac{1}{3} \leq s \leq \frac{2}{3}}, \\
\gamma_{R, 3}(s)=\begin{bmatrix} b & 0 \\ 0 & R-(R-a)h(3s-2) \end{bmatrix}, \quad &\displaystyle{\frac{2}{3} \leq s \leq 1}.
\end{cases}
\]
Note that $\gamma_{R}(0)=A$ and $\gamma_{R}(1)=B$. 
A direct computation gives  
\[
K_{\gamma_{R, 1}(s)}^{\phi}(\gamma_{R, 1}^{\prime}(s), \gamma_{R, 1}^{\prime}(s))=\frac{\{(a+(R-a)h(3s))^{\prime}\}^{2}}{(a+(R-a)h(3s))^{\theta}} 
\]
and 
\[
K_{\gamma_{R, 3}(s)}^{\phi}(\gamma_{R, 3}^{\prime}(s), \gamma_{R, 3}^{\prime}(s))=\frac{\{(R-(R-a)h(3s-2))^{\prime}\}^{2}}{(R-(R-a)h(3s-2))^{\theta}}. 
\]
Hence, 
\[
L_{\phi}(\gamma_{R, 1})
=\int_{0}^{1/3} \sqrt{K_{\gamma_{R, 1}(s)}^{\phi}(\gamma_{R, 1}^{\prime}(s), \gamma_{R, 1}^{\prime}(s))}\,ds
=\frac{R^{1-\theta/2}-a^{1-\theta/2}}{\displaystyle{1-{\theta}/{2}}}
\]
and 
\[
L_{\phi}(\gamma_{R, 3})
=\int_{2/3}^{1} \sqrt{K_{\gamma_{R, 3}(s)}^{\phi}(\gamma_{R, 3}^{\prime}(s), \gamma_{R, 3}^{\prime}(s))}\,ds
=\frac{R^{1-\theta/2}-a^{1-\theta/2}}{\displaystyle{1-{\theta}/{2}}}. 
\]
We will compute $L_{\phi}(\gamma_{R, 2})$. 
Since 
\[
U^{\prime}(s)
=\frac{\pi}{2}\begin{bmatrix} -\sin(2^{-1}\pi s) & -\cos(2^{-1}\pi s) \\ \cos(2^{-1}\pi s) & -\sin(2^{-1}\pi s) \end{bmatrix}
=U(s)\begin{bmatrix} 0 & -\pi/2 \\ \pi/2 & 0 \end{bmatrix}, 
\]
we have 
\begin{align*}
\gamma_{R, 2}^{\prime}(s)
&=3h^{\prime}(3s-1)\left\{ U^{\prime}(h(3s-1))\begin{bmatrix} R & 0 \\ 0 & b \end{bmatrix}U(h(3s-1))^{\ast}\right. \\
&\qquad\qquad\qquad \ \left. +U(h(3s-1))\begin{bmatrix} R & 0 \\ 0 & b \end{bmatrix}(U(h(3s-1))^{\ast})^{\prime} \right\} \\
&=3h^{\prime}(3s-1)U(h(3s-1))\begin{bmatrix} 0 & (R-b)\pi/2 \\ (R-b)\pi/2 & 0 \end{bmatrix}U(h(3s-1))^{\ast}.
\end{align*}
Then, 
\begin{align*}
&K_{\gamma_{R, 2}(s)}^{\phi}(\gamma_{R, 2}^{\prime}(s), \gamma_{R, 2}^{\prime}(s)) \\
&=(3h^{\prime}(3s-1))^{2} K_{\mathrm{diag}(R, b)}^{\phi}\left(\begin{bmatrix} 0 & (R-b)\pi/2 \\ (R-b)\pi/2 & 0 \end{bmatrix}, \begin{bmatrix} 0 & (R-b)\pi/2 \\ (R-b)\pi/2 & 0 \end{bmatrix}\right) \\
&=(3h^{\prime}(3s-1))^{2}\left\{\frac{((R-b)\pi/2)^{2}}{\phi(R, b)}+\frac{((R-b)\pi/2)^{2}}{\phi(b, R)}\right\} \\
&=(3h^{\prime}(3s-1))^{2}\frac{2^{\theta-1}\pi^{2}(R-b)^{2}}{(R+b)^{\theta}}.
\end{align*}
Thus, we obtain 
\begin{align*}
L_{\phi}(\gamma_{R, 2})
=\int_{1/3}^{2/3} \sqrt{K_{\gamma_{R, 2}(s)}^{\phi}(\gamma_{R, 2}^{\prime}(s), \gamma_{R, 2}^{\prime}(s))}\,ds
&=\frac{2^{(\theta-1)/2}\pi(R-b)}{(R+b)^{\theta/2}} \int_{1/3}^{2/3} 3h^{\prime}(3s-1)\,ds\\
&=\frac{2^{(\theta-1)/2}\pi(R-b)}{(R+b)^{\theta/2}}. 
\end{align*}
Then, 
\[
L_{\phi}(\gamma_{R})=\frac{2(R^{1-\theta/2}-a^{1-\theta/2})}{\displaystyle{1-{\theta}/{2}}}+\frac{2^{(\theta-1)/2}\pi(R-b)}{(R+b)^{\theta/2}}, 
\]
and hence, it follows that 
\[
\delta_{\phi}(A, B) \leq L_{\phi}(\gamma_{R}) \xrightarrow[R \to \infty]{} \frac{2a^{1-\theta/2}}{\displaystyle{{\theta}/{2}-1}}. 
\]

We will show that $L_{\phi}(\gamma)>2a^{1-\theta/2}(\theta/2-1)^{-1}$ holds for all $C^{1}$-curves from $A$ to $B$ by contradiction. 
Suppose that there exists a $C^{1}$-curve $\gamma : [0, 1] \to \mathbb{P}_{2}$ from $A$ to $B$ with $L_{\phi}(\gamma) \leq 2a^{1-\theta/2}(\theta/2-1)^{-1}$. 

Let $\lambda_{1}(t), \lambda_{2}(t)$ be the eigenvalues of $\gamma(t)$ with $\lambda_{1}(t) \geq \lambda_{2}(t)>0$ for every $t \in [0, 1]$. 
Suppose that the eigenvalues coincide at some $t$, and let $t_{0} \in (0, 1)$ be the first such time.  
Then $\lambda_{1}(t)>\lambda_{2}(t)$ for all $t \in [0, t_{0})$. 
Let $P_{1}(t)$ be the spectral projection corresponding to $\lambda_{1}(t)$. 
Then, 
\[
\gamma(t)=\lambda_{1}(t)P_{1}(t)+\lambda_{2}(t)(I-P_{1}(t)),
\]
and hence 
\begin{align*}
\gamma^{\prime}(t)
&=\lambda^{\prime}_{1}(t)P_{1}(t)+\lambda_{1}(t)P^{\prime}_{1}(t)+\lambda^{\prime}_{2}(t)(I-P_{1}(t))-\lambda_{2}(t)P^{\prime}_{1}(t) \\
&=\lambda^{\prime}_{1}(t)P_{1}(t)+\lambda^{\prime}_{2}(t)(I-P_{1}(t))+(\lambda_{1}(t)-\lambda_{2}(t))P^{\prime}_{1}(t)
\end{align*}
for all $t \in [0, t_{0})$. 
Here, for each $t \in [0, t_{0})$, choose a unitary matrix $V(t) \in \mathbb{M}_{2}$ that diagonalize $\gamma(t)$ and put 
\[
V(t)^{\ast}P_{1}^{\prime}(t)V(t)
=\begin{bmatrix} 0 & a(t) \\ \overline{a(t)} & 0 \end{bmatrix}. 
\]
Note that $P_{1}(t)P_{1}^{\prime}(t)P_{1}(t)=0$ and $(I-P_{1}(t))P_{1}^{\prime}(t)(I-P_{1}(t))=0$ imply that the diagonal entries of $V(t)^{\ast}P_{1}^{\prime}(t)V(t)$ are $0$. 
Also, note that $\|P_{1}^{\prime}(t)\|^{2}_{\mathrm{HS}}=2|a(t)|^{2}$. 
With $V(t)$ and $a(t)$, we obtain 
\begin{align*}
V(t)^{\ast}\gamma^{\prime}(t)V(t)
&=\lambda^{\prime}_{1}(t)\begin{bmatrix} 1 & 0 \\ 0 & 0 \end{bmatrix} 
  +\lambda^{\prime}_{2}(t)\begin{bmatrix} 0 & 0 \\ 0 & 1 \end{bmatrix}
  +(\lambda_{1}(t)-\lambda_{2}(t))\begin{bmatrix} 0 & a(t) \\ \overline{a(t)} & 0 \end{bmatrix} \\
&=\begin{bmatrix} \lambda^{\prime}_{1}(t) & (\lambda_{1}(t)-\lambda_{2}(t))a(t) \\ (\lambda_{1}(t)-\lambda_{2}(t))\overline{a(t)} & \lambda^{\prime}_{2}(t) \end{bmatrix}. 
\end{align*}
Thus, it follows that 
\begin{equation}\label{Kgamma}
\begin{aligned}
K^{\phi}_{\gamma(t)}(\gamma^{\prime}(t), \gamma^{\prime}(t))
&=K^{\phi}_{V(t)^{\ast}\gamma(t)V(t)}(V(t)^{\ast}\gamma^{\prime}(t)V(t), V(t)^{\ast}\gamma^{\prime}(t)V(t)) \notag \\
&=K^{\phi}_{\mathrm{diag}(\lambda_{1}(t), \lambda_{2}(t))}(V(t)^{\ast}\gamma^{\prime}(t)V(t), V(t)^{\ast}\gamma^{\prime}(t)V(t)) \notag\\
&=\left(\frac{\lambda^{\prime}_{1}(t)}{\lambda_{1}(t)^{\theta/2}}\right)^{2}
    +\left(\frac{\lambda^{\prime}_{2}(t)}{\lambda_{2}(t)^{\theta/2}}\right)^{2}
    +\frac{2^{\theta}(\lambda_{1}(t)-\lambda_{2}(t))^{2}}{(\lambda_{1}(t)+\lambda_{2}(t))^{\theta}} \cdot 2|a(t)|^{2} \notag \\
&=\left(\frac{\lambda^{\prime}_{1}(t)}{\lambda_{1}(t)^{\theta/2}}\right)^{2}
    +\left(\frac{\lambda^{\prime}_{2}(t)}{\lambda_{2}(t)^{\theta/2}}\right)^{2}
    +\frac{2^{\theta}(\lambda_{1}(t)-\lambda_{2}(t))^{2}}{(\lambda_{1}(t)+\lambda_{2}(t))^{\theta}}\|P_{1}^{\prime}(t)\|^{2}_{\mathrm{HS}} \notag \\
&=\left(\left(\frac{\lambda_{1}(t)^{1-\theta/2}}{\theta/2-1}\right)^{\prime}\right)^{2}
    +\left(\left(\frac{\lambda_{2}(t)^{1-\theta/2}}{\theta/2-1}\right)^{\prime}\right)^{2} \notag \\
&\textcolor{white}{=\left(\left(\lambda_{1}(t)^{1-\theta/2}\right)^{\prime}\right)^{2}} \ \ \ +\frac{2^{\theta}(\lambda_{1}(t)-\lambda_{2}(t))^{2}}{(\lambda_{1}(t)+\lambda_{2}(t))^{\theta}}\|P_{1}^{\prime}(t)\|^{2}_{\mathrm{HS}}.
\end{aligned}
\end{equation}
This yields 
\[
\left|\left(\frac{\lambda_{i}(t)^{1-\theta/2}}{\theta/2-1}\right)^{\prime}\right| \leq \sqrt{K^{\phi}_{\gamma(t)}(\gamma^{\prime}(t), \gamma^{\prime}(t))}
\]
for $i=1, 2$ and $t \in [0, t_{0})$ 
Moreover, by the fundamental theorem of calculus, we obtain 
\begin{align*}
\frac{1}{\theta/2-1}\left|\lambda_{i}(t)^{1-\theta/2}-\lambda_{i}(0)^{1-\theta/2}\right| 
&=\left|\frac{\lambda_{i}(t)^{1-\theta/2}}{\theta/2-1}-\frac{\lambda_{i}(0)^{1-\theta/2}}{\theta/2-1}\right| \\
&\leq \int_{0}^{t} \sqrt{K^{\phi}_{\gamma(s)}(\gamma^{\prime}(s), \gamma^{\prime}(s))}\,ds \\
&\leq L_{\phi}(\gamma)
\leq \frac{2a^{1-\theta/2}}{\theta/2-1}.
\end{align*}
for $i=1, 2$ and each $t \in [0, t_{0})$. 
Note that $\lambda_{1}(0)=a$ and $\lambda_{2}(0)=b$. 
Hence, this gives 
\[
\frac{\lambda_{1}(t)^{1-\theta/2}}{\theta/2-1} \leq \frac{3a^{1-\theta/2}}{\theta/2-1}
\quad \text{and} \quad 
\frac{\lambda_{2}(t)^{1-\theta/2}}{\theta/2-1} \geq \frac{b^{1-\theta/2}}{\theta/2-1}-\frac{2a^{1-\theta/2}}{\theta/2-1}
\]
for each $t \in [0, t_{0})$. 
Since we chose $a, b>0$ so that $a/b>M_{\theta}=(5^{2/(\theta-2)})/s_{0}$, we have 
\begin{align}\label{ratiooflambdas}
\left(\frac{\lambda_{2}(t)}{\lambda_{1}(t)}\right)^{\theta/2-1}
=\frac{\displaystyle{\frac{\lambda_{1}(t)^{1-\theta/2}}{\theta/2-1}}}{\displaystyle{\frac{\lambda_{2}(t)^{1-\theta/2}}{\theta/2-1}}} \notag
\leq \frac{\displaystyle{\frac{3a^{1-\theta/2}}{\theta/2-1}}}{\displaystyle{\frac{b^{1-\theta/2}}{\theta/2-1}-\frac{2a^{1-\theta/2}}{\theta/2-1}}}
&=\frac{3a^{1-\theta/2}}{b^{1-\theta/2}-2a^{1-\theta/2}} \\
&=\frac{3}{(a/b)^{\theta/2-1}-2}
<s^{\theta/2-1}_{0}
\end{align}
for each $t \in [0, t_{0})$. 
Then, the continuity of $\lambda_{2}(t)/\lambda_{1}(t)$ yields 
\[
1=\lim_{t \uparrow t_{0}} \left(\frac{\lambda_{2}(t)}{\lambda_{1}(t)}\right)^{\theta/2-1} \leq \frac{3}{(a/b)^{\theta/2-1}-2}<s_{0}^{\theta/2-1}<1, 
\]
which is a contradiction. 
Therefore, $\lambda_{1}(t)>\lambda_{2}(t)$ holds for every $t \in [0, 1]$. 
It also follows that $\eqref{Kgamma}$ and $\eqref{ratiooflambdas}$ hold for every $t \in [0, 1]$.

Since 
\begin{align*}
\frac{2^{\theta}(\lambda_{1}(t)-\lambda_{2}(t))^{2}}{(\lambda_{1}(t)+\lambda_{2}(t))^{\theta}}
&=\frac{2^{\theta}\left(\displaystyle{1-\frac{\lambda_{2}(t)}{\lambda_{1}(t)}}\right)^{2}}{\left(\displaystyle{1+\frac{\lambda_{2}(t)}{\lambda_{1}(t)}}\right)^{\theta}}\left({\theta}/{2}-1\right)^{2} 
\cdot \left(\frac{\lambda_{1}(t)^{1-\theta/2}}{\displaystyle{{\theta}/{2}-1}}\right)^{2} \\
&=f_{\theta}\left(\frac{\lambda_{2}(t)}{\lambda_{1}(t)}\right) \cdot \left(\frac{\lambda_{1}(t)^{1-\theta/2}}{\displaystyle{{\theta}/{2}-1}}\right)^{2} 
\end{align*}
and we have $\eqref{ratiooflambdas}$, it follows that 
\begin{align*}
K^{\phi}_{\gamma(t)}(\gamma^{\prime}(t), \gamma^{\prime}(t))
&=\left(\left(\frac{\lambda_{1}(t)^{1-\theta/2}}{\displaystyle{{\theta}/{2}-1}}\right)^{\prime}\right)^{2}
    +\left(\left(\frac{\lambda_{2}(t)^{1-\theta/2}}{\displaystyle{{\theta}/{2}-1}}\right)^{\prime}\right)^{2} \\
&\textcolor{white}{=\left(\left(\lambda_{1}(t)^{1-\theta/2}\right)^{\prime}\right)^{2}} \ \ \ +\frac{2^{\theta}(\lambda_{1}(t)-\lambda_{2}(t))^{2}}{(\lambda_{1}(t)+\lambda_{2}(t))^{\theta}}\|P_{1}^{\prime}(t)\|^{2}_{\mathrm{HS}} \\
&=\left(\left(\frac{\lambda_{1}(t)^{1-\theta/2}}{\displaystyle{{\theta}/{2}-1}}\right)^{\prime}\right)^{2}+\left(\left(\frac{\lambda_{2}(t)^{1-\theta/2}}{\displaystyle{{\theta}/{2}-1}}\right)^{\prime}\right)^{2} \\
&\textcolor{white}{=\left(\left(\frac{\lambda_{1}(t)^{1-\theta/2}}{\theta/2-1}\right)^{\prime}\right)^{2}} \ 
  +f_{\theta}\left(\frac{\lambda_{2}(t)}{\lambda_{1}(t)}\right) \cdot \left(\frac{\lambda_{1}(t)^{1-\theta/2}}{\displaystyle{{\theta}/{2}-1}}\right)^{2}\|P_{1}^{\prime}(t)\|^{2}_{\mathrm{HS}} \\
&\geq \left(\left(\frac{\lambda_{1}(t)^{1-\theta/2}}{\displaystyle{{\theta}/{2}-1}}\right)^{\prime}\right)^{2}+2\left(\frac{\lambda_{1}(t)^{1-\theta/2}}{\displaystyle{{\theta}/{2}-1}}\right)^{2}\|P_{1}^{\prime}(t)\|^{2}_{\mathrm{HS}}
\end{align*}
for any $t \in [0, 1]$. 
Let $\delta : [0, 1] \to \mathbb{H}_{2}$ be a $C^{1}$-curve defined by 
\[
\delta(t)=\frac{1}{\sqrt{2}}\frac{\lambda_{1}(t)^{1-\theta/2}}{\displaystyle{{\theta}/{2}-1}}(2P_{1}(t)-I). 
\]
It is easy to see that 
\[
\|\delta(t)\|_{\mathrm{HS}}=\frac{\lambda_{1}(t)^{1-\theta/2}}{\displaystyle{{\theta}/{2}-1}}>0 
\]
and
\begin{align*}
\|\delta^{\prime}(t)\|^{2}_{\mathrm{HS}}
&=\left(\left(\frac{\lambda_{1}(t)^{1-\theta/2}}{\displaystyle{{\theta}/{2}-1}}\right)^{\prime}\right)^{2}+2\left(\frac{\lambda_{1}(t)^{1-\theta/2}}{\displaystyle{{\theta}/{2}-1}}\right)^{2}\|P_{1}^{\prime}(t)\|^{2} \\
&\leq K^{\phi}_{\gamma(t)}(\gamma^{\prime}(t), \gamma^{\prime}(t))
\end{align*}
since $(2P_{1}(t)-I)^{2}=I$ and $\mathrm{Tr}((2P_{1}(t)-I)P^{\prime}_{1}(t))=0$. 
Hence, it follows that 
\begin{equation}\label{contra1}
L_{\mathrm{Euclid}}(\delta)
=\int_{0}^{1} \|\delta^{\prime}(t)\|_{\mathrm{HS}}\,dt 
\leq \int_{0}^{1} \sqrt{K^{\phi}_{\gamma(t)}(\gamma^{\prime}(t), \gamma^{\prime}(t))}\,dt
=L_{\phi}(\gamma)
\leq \frac{2a^{1-\theta/2}}{\displaystyle{{\theta}/{2}-1}}
\end{equation}
by assumption, where $L_{\mathrm{Euclid}}(\cdot)$ denotes the Euclidean length in $\mathbb{H}_{2}$ identified with $\mathbb{R}^{4}$. 

It is immediate that $\delta(1)=-\delta(0)$. 
Since a function $g : [0, 1] \to \mathbb{R}$ defined by $g(s)=\langle \delta(s), \delta(0) \rangle_{\mathrm{HS}}$ is continuous, 
$g(0)>0$ and $g(1)=-g(0)<0$, by the intermediate value theorem, there exists $s_{1} \in (0, 1)$ such that $g(s_{1})=0$. 
Since $\delta(s_{1}) \neq 0$, we obtain 
\begin{align}\label{contra2}
L_{\mathrm{Euclid}}(\delta)
&=\int_{0}^{s_{1}} \|\delta^{\prime}(t)\|_{\mathrm{HS}}\,dt+\int_{s_{1}}^{1} \|\delta^{\prime}(t)\|_{\mathrm{HS}}\,dt \notag \\
&\geq \left\|\int_{0}^{s_{1}} \delta^{\prime}(t)\,dt\right\|_{\mathrm{HS}}+\left\|\int_{s_{1}}^{1} \delta^{\prime}(t)\,dt\right\|_{\mathrm{HS}} \notag \\
&=\|\delta(s_{1})-\delta(0)\|_{\mathrm{HS}}+\|\delta(1)-\delta(s_{1})\|_{\mathrm{HS}} \notag \\
&=2\sqrt{\left(\frac{a^{1-\theta/2}}{\displaystyle{{\theta}/{2}-1}}\right)^{2}+\|\delta(s_{1})\|^{2}_{\mathrm{HS}}} \notag \\
&>\frac{2a^{1-\theta/2}}{\displaystyle{{\theta}/{2}-1}}.
\end{align} 
$\eqref{contra1}$ and $\eqref{contra2}$ do not hold simultaneously, and hence, 
there does not exist a $C^{1}$-curve $\gamma : [0, 1] \to \mathbb{P}_{2}$ from $A$ to $B$ with $L_{\phi}(\gamma) \leq 2a^{1-\theta/2}(\theta/2-1)^{-1}$. 
Therefore, 
\[
L_{\phi}(\gamma)>\frac{2a^{1-\theta/2}}{\displaystyle{{\theta}/{2}-1}}
\]
holds for all $C^{1}$-curves $\gamma$ from $A$ to $B$. 
Recall that we established an inequality 
\[
\delta_{\phi}(A, B) \leq \frac{2a^{1-\theta/2}}{\displaystyle{{\theta}/{2}-1}}. 
\]
in the second paragraph of the present proof. 
Then it can be concluded that 
there does not exist a $C^{1}$-curve $\gamma : [0, 1] \to \mathbb{P}_{2}$ from $A$ to $B$ with $L_{\phi}(\gamma)=2a^{1-\theta/2}(\theta/2-1)^{-1}$. 
\end{proof}

\begin{rem}
Note that it follows that $\delta_{\phi}(A, B)=\frac{\displaystyle{2a^{1-\theta/2}}}{\displaystyle{{\theta}/{2}-1}}$ by the proof above. 
\end{rem}


\section*{Acknowledgements} 
The author is grateful to Professor Yoshimichi Ueda for encouraging him to contact Professor Fumio Hiai about Example $\ref{counterexm}$ and Theorem $\ref{conj}$, 
and editorial supports to these notes. 
The author expresses his gratitude to Professor Hiai for kindly reading these notes and offering many helpful comments. 


\section*{Use of AI tools}
The author used the free version of ChatGPT-6 Luna to improve the English expressions and check for typos.  
No AI tool was used for the mathematical content in these notes. 


\end{document}